\documentclass[12pt,reqno]{amsart}

\usepackage{amssymb,amsmath,amsthm,mathtools,wasysym,calc,verbatim,enumitem,tikz,pgfplots,url,mathrsfs,fullpage,bbm,comment}
\usepackage[noadjust]{cite}
\usepackage{comment}
\mathtoolsset{showonlyrefs}
\pgfplotsset{compat=1.18}
\newtheorem{theorem}{Theorem}[section]

\newtheorem{lemma}[theorem]{Lemma}

\newtheorem{observation}[theorem]{Observation}

\usepackage[hidelinks]{hyperref}

\renewcommand{\phi}{\varphi}
\renewcommand{\leq}{\le}
\renewcommand{\geq}{\ge}

\newcommand{\eps}{\varepsilon}

\newcommand{\E}{\mathbb{E}}

\def\1{\mathbbm{1}}

\usepackage{tikz-cd}
\usetikzlibrary{positioning,arrows.meta,calc}

\renewcommand{\le}{\leqslant}
\renewcommand{\ge}{\geqslant}

\newcommand{\R}{\mathbb R}

\newcommand\half{\frac{1}{2}}

\newtheorem*{remark}{Remark}

\newtheorem*{aistatement}{AI Statement}

\newcommand\Burr{Burr}
\newcommand\Chvatal{Chvat\'al}
\newcommand\Conlon{Conlon}
\newcommand\Eaton{Eaton}
\newcommand\Erdos{Erd\H{o}s}
\newcommand\Fox{Fox}
\newcommand\Graham{Graham}

\newcommand\Ramsey{Ramsey}
\newcommand\Rodl{R\"odl}
\newcommand\Rucinski{Ruci\'nski}
\newcommand\Sudakov{Sudakov}
\newcommand\Szekeres{Szekeres}
\newcommand\Szemeredi{Szemer\'edi}
\newcommand\Trotter{Trotter}

\newcommand\andequation[2]{\[\phantom{#2}#1\qquad\text{and}\qquad#2\phantom{#1}\]}

\title{The Multicolour Ramsey Number of Triangle-free Graphs with Bounded Degree}
\author{Sean Jaffe and Daniel Naylor}
\email{\{scj47, dn410\}@cam.ac.uk}
\thanks{Sean Jaffe is supported by the ``DA EPSRC Heilbronn Institute for
Mathematical Research doctoral training 2025'', grant No. UKRI3009} 

\begin{document}

\begin{abstract}
    We show that if $H$ is a graph of maximum degree $\Delta$ and every edge of
    $H$ is contained in at most $\Delta^{o(1)}$ triangles, then the $r$-colour
    Ramsey number $R_r(H)$ satisfies
    \[
        R_r(H)
        \le 2^{\Delta^{1 + o(1)}}|H|
    ,\]
    where the $o(1)$ tends to $0$ as $\Delta \to \infty$.
\end{abstract}
\maketitle

\vspace{-2em}

\section{Introduction}

The $r$-colour Ramsey number $R_r(H)$ is the smallest positive integer $n$ such
that every $r$-colouring of the edges of $K_n$ contains a monochromatic copy of
$H$.
\Ramsey{} \cite{ramsey_problem_1930} showed that these numbers are always
finite, and a few years later, \Erdos{} and \Szekeres{}
\cite{erdos_combinatorial_1935} proved the bound $R_r(K_k) \le r^{rk}$.

In this paper, we study $R_r(H)$ in the case where $H$ is a graph with maximum
degree at most $\Delta$.
The $r = 2$ case has received significant study, and the best known bound is
from \Conlon{}, \Fox{} and \Sudakov{} \cite{conlon_two_2012}, who showed that
\[ R_2(H) \le 2^{O(\Delta \log \Delta)}|H|,\] which is close to optimal: \Graham{}, \Rodl{} and \Rucinski{}
\cite{graham_bipartite_2001} showed that if $H$ is a random graph of maximum
degree $\Delta$, then $R_2(H) = 2^{\Omega(\Delta)}|H|$ with high probability.

When $r > 2$, the best known bound is 
\[ R_r(H) \le 2^{O_r(\Delta^2)} |H|, \] 
due to \Fox{} and \Sudakov{} \cite{fox_density_2009}.
The best known lower bound is still $2^{\Omega(\Delta)}|H|$, leaving a large gap
compared to the $r = 2$ case.
Our main result closes this gap in the case where $H$ has few triangles.

\begin{theorem}\label{thm:main}
    Let $r, \Delta \ge 2$, and $H$ a graph with maximum degree at most $\Delta$ such that every edge is contained in at most $\Delta^{o(1)}$ triangles.
    Then
    \[
        R_r(H)
        \le 2^{\Delta^{1 + o(1)}}|H|
    ,\]
    where the $o(1)$ tends to $0$ as $\Delta \to \infty$.
\end{theorem}

In particular, using the lower bound of \Graham{}, \Rodl{} and \Rucinski{}~\cite{graham_bipartite_2001} and the fact that a random $\Delta$-regular graph has no overlapping triangles with high probability, Theorem~\ref{thm:main} shows that random $\Delta$-regular graphs have $r$-colour Ramsey number $2^{\Delta^{1 + o(1)}}|H|$ with high probability.

\subsection{A brief history of Ramsey numbers of bounded degree graphs}

The study of Ramsey numbers of sparse graphs was initiated by \Burr{} and
\Erdos{} \cite{burr_stefan_a_magnitude_1975} in 1975.
They conjectured that for each positive integer $\Delta$, there is a constant
$c(\Delta)$ such that 
\[ R_2(H) \le c(\Delta)|H|\] for every graph $H$ with maximum
degree $\Delta$.
\Chvatal, \Rodl{}, \Szemeredi{} and
\Trotter{} \cite{chvatal_ramsey_1983} resolved this question in 1983, but only obtained a tower-type bound on $c(\Delta)$, due to the use of \Szemeredi{}'s regularity lemma. Later, \Eaton{} \cite{eaton_ramsey_1998} improved this dependence to double exponential in $\Delta$, using a weaker form of the regularity lemma. Then 
\Graham{}, \Rodl{} and \Rucinski{} \cite{graham_graphs_2000} proved that one can take
\[ c(\Delta)
\le 2^{O(\Delta \log^2 \Delta)},\] 
and conversely showed that their bound was close to sharp by showing that random graphs $H$ (in fact random bipartite graphs) of maximum degree $\Delta$ satisfy
\[  R_2(H) \geq 2^{\Omega(\Delta)} |H|.\]
More recently there has been some work closing this gap. In 2012 \Conlon{}, \Fox{} and \Sudakov{} \cite{conlon_two_2012} proved
\[ c(\Delta) \le 2^{O(\Delta \log \Delta)} \] 
and  \Conlon{} \cite{conlon_hypergraph_2009} and, independently, \Fox{}
and \Sudakov{} \cite{fox_density_2009} used a refined version of dependent random choice to prove that for bipartite $H$ we have 
\[ R_2(H) \le 2^{O(\Delta)}|H|,\]
which has been subsequently improved by
\Conlon{}, \Fox{} and \Sudakov{} \cite{conlon_short_2016} to $R_2(H) \le 2^{\Delta + 6}|H|$. So the bipartite case is well understood and in general it is believed~\cite{georgakopoulos_recent_2015} that 
\[ R_2(H) \le 2^{O(\Delta)}
|H|.\] 
In this paper we are interested in the $r$-colour version of this problem, for $r > 2$, for which our understanding has progressed considerably slower, although the same rough bound is conjectured to be
\[R_r(H) \le 2^{\Delta^{1+o(1)}}|H| .\]
The best known result in the $r > 2$ case, an argument using dependent random
choice due to \Fox{} and \Sudakov{} \cite{fox_density_2009}, gives
\[ R_r(H) \le
2^{O_r(\chi \Delta)}|H|,\]
where $\chi$ is the chromatic number of $H$.
In particular, this shows that the conjectured bound $R_r(H) \le 2^{\Delta^{1 +
o(1)}}|H|$ holds whenever $H$ has chromatic number $\Delta^{o(1)}$.

Our main result, Theorem~\ref{thm:main}, shows that the conjectured bound is
true for graphs with few triangles.
For arbitrary bounded degree graphs, our bound does much worse than the
dependent random choice argument of \Fox{} and \Sudakov{}; in particular,
their bound remains the best upper bound for these multicolour Ramsey numbers in general.

\begin{remark}
While polishing this paper, Dragani\'{c} and Sudakov posted a preprint~\cite{DraganicSudakov2026} where they gave a beautiful presentation of an AI proof that $R_r(H) \leq 2^{C_r\Delta}|H|$, for all $r\geq 2$ and all graphs $H$ with maximum degree $\Delta$.
\end{remark}

\begin{aistatement}
The results of this paper were obtained almost a year ago. AI did not assist in their discovery. 
\end{aistatement}

\section{Proof overview}\label{sec:defs-and-proof-of-main}

In this section, we give an outline of our proof in the case where $H$ is triangle-free and $r = 3$.

Throughout the rest of this paper, we fix
\andequation{\Delta \ge 100,}{T \ge 1}
and $H$ a graph with maximum degree at most $\Delta$ with every edge contained in at most $T$ triangles.

Given a graph $G$ and disjoint subsets $X, Y \subset V(G)$, let $d_G(X, Y)$
denote the density of edges in $G$ between $X$ and $Y$, that is,
\[
    d_G(X, Y)
    = \frac{|\{(x, y) \in X \times Y : xy \in E(G)\}|}{|X||Y|}
.\]
Given disjoint $X, Y \subset V(G)$, the ordered pair
$(X, Y)$ is \emph{bi-$(\eps_1, \eps_2, \rho)$-dense} if
\[
    |X'| \ge \eps_1 |X| \quad \text{ and } \quad |Y'| \ge \eps_2 |Y|
    \qquad \Longrightarrow  \qquad d(X', Y') \ge \rho
\]
for every pair of sets $X' \subset X$ and $Y' \subset Y$.
When $\eps_1 = \eps_2$, we say that the pair $(X,Y)$ is bi-$(\eps, \rho)$-dense.
We say that $G$ is bi-$(\eps, \rho)$-dense if $d(X, Y) \ge \rho$ whenever
$X, Y \subseteq V(G)$ are disjoint and satisfy $|X|, |Y| \ge \eps|V(G)|$.

\subsection{Outline of the proof} Let $E(K_n) = G_1 \cup G_2 \cup G_3$ be a $3$-colouring of $K_n$.

We start by discussing \Graham{}, \Rodl{} and \Rucinski{}'s~\cite{graham_graphs_2000} proof of $R_2(H) \le 2^{O(\Delta \log^2 \Delta)}|H|$. Their proof begins by describing an algorithm which shows that if $G_1$ is bi-$(\frac{1}{4\Delta^2}\delta^{\Delta}, \delta)$-dense, then it contains a copy of $H$. The algorithm embeds the vertices $V(H) = \{x_1, \ldots, x_h\}$ one at a time to $v_1, \ldots, v_h$, so at step $t$ some image $v_t$ is chosen for $x_t$. Ignoring injectivity, the set of available images for $x_i$ at step $t$ is
\[
    C_i(t) = \bigcap_{\substack{x_i x_j \in E(H) \\ j \le t}} N_{G_1}(v_j)
,\]
and the key idea of the algorithm is to make sure that these sets do not shrink too fast.
Indeed, using the bi-density of $G_1$, at each step one can show that there exists a choice of embedding $x_t \mapsto v_t$ such that each $C_i$ shrinks by a factor of at most $\delta$.
Since each $C_i$ shrinks at most $\Delta$ times, it follows that
\[
    |C_i(t)| \ge \delta^\Delta n \gg |H|
,\]
so indeed these sets always stay moderately large.
The lower bound $\gg |H|$ is important here so that the embedding can be made injective.

Thus, if $G_1$ does not contain a copy of $H$, then there exist disjoint sets $V_1$, $V_2$ of size $\delta^{O(\Delta)}n$ such that $d_{G_1}(V_1, V_2) \le \delta$.
Now either $G_1[V_i]$ has a copy of $H$, or we can apply this observation again to find sets $V_{i,1}, V_{i,2} \subseteq V_i$ of size $\delta^{O(2\Delta)}n$ such that $d_{G_1}(V_{i,1}, V_{i,2}) \le \delta$.
By carefully iterating this idea $O(\log \Delta)$ times, we can find sets $X_1, \ldots, X_{8\Delta}$ of size $\delta^{O(\Delta\log \Delta)}n$ such that the density in colour $1$ between any pair is small.
In particular, setting $\delta = \frac{1}{8\Delta}$ and $V' = X_1 \cup \cdots \cup X_{8\Delta}$, we see that if $G_1$ does not have a copy of $H$, then there is a subset $V'$ of size $2^{-O(\Delta \log^2\Delta)}n$ such that the edge density of $G_1[V']$ is at most $\frac{1}{4\Delta}$.
The bound on $R_2(H)$ then follows easily: since the density of colour $2$ is at least $1 - \frac{1}{4\Delta}$, $H$ can now be embedded in colour $2$ by a straightforward greedy algorithm.

The key step in this bound on $R_2(H)$ was to show that if $G_1$ has no copy of $H$, then there exists $V'$ of size $2^{-O(\Delta\log^2\Delta)} n$ such that the density of $G_1[V']$ is at most $O(\Delta^{-1})$.
More generally, the same technique shows that for any $\delta$ there exists $V'$ of size $\delta^{O(\Delta \log \Delta)} n$ such that the density of $G_1[V']$ is at most $\delta$.
To prove our bound in the case where $H$ is triangle-free and $r = 3$, we will show that if neither $G_1$ nor $G_2$ contains a copy of $H$, then there exists a subset $V''$ of size $\delta^{O(\Delta \log^2 \Delta)}n$ such that the density of edges in colours $1$ and $2$ is at most $\delta$.
The bound on the Ramsey number will then easily follow by considering a greedy embedding into $G_3$.

To show this, we use a new embedding algorithm (see Lemma~\ref{lemma:new-embedding-algorithm} below).
In this context, the new embedding algorithm shows that there exists some choice of parameters
\[
    \delta_1
    = \Delta^{-O(1)}\delta_2
    ,\qquad
    \delta_2 = \Delta^{-O(1)}
\]
such that if the density of $G_1[V']$ is at most $\delta_1$, and $(G_1 \cup G_2)[V']$ is bi-$(\delta_2^{3\Delta}, \delta_2)$-dense, then there is a copy of $H$ in $G_2[V']$.
Thus, given a set $V'$ as above, if there is no copy of $H$ in $G_2[V']$, then there exist subsets $V_1, V_2 \subseteq V'$ of size
\[
    |V_i|
    = \delta_2^{3\Delta}|V'|
    = \delta_2^{O(\Delta\log\Delta)} n
\]
such that $d_{G_1 \cup G_2}(V_1, V_2)$ is at most $\delta_2$.
Iterating this whole procedure $O(\log\Delta)$ times, just as in the proof of \Graham{}, \Rodl{} and \Rucinski{}, we deduce that such a set $V''$ must exist.

For $r > 3$, we continue the same strategy, with parameters
\[
    \delta_i
    = \Delta^{-O(1)}\delta_{i + 1}
\]
for $i \le r - 2$, and $\delta_{r - 1} = \Delta^{-O(1)}$.

\subsection{A new embedding lemma} We now state precisely the new embedding lemma mentioned above.
In our application, we will set $G = G_{r' + 1}$ and $G' = G_1 \cup \cdots \cup G_{r'}$, where $1, \ldots, r'$ are the colours that have been processed so far.

\begin{lemma}
    \label{lemma:new-embedding-algorithm}
    Let $0 < \delta \le \Delta^{-10}$ and let $H$ be $k$-partite
    with parts $V_1(H), \ldots, V_k(H)$.
    Let $G$ and $G'$ be edge-disjoint $k$-partite graphs with parts $V_1,
    \ldots, V_k$ such that $|V_i| \ge 2\delta^{-2\Delta} |V_i(H)|$ for each $i$.
    Suppose that, for each $i \neq j$,
    \begin{enumerate}[label=(\alph*)]
        \item $(V_i, V_j)$ is bi-$(\delta^{3\Delta}, \delta)$-dense in
            $G \cup G'$.
            \label{enumitem:union-bidense}
        \item $d_{G'}(V_i, V_j) \le \delta^{2T + 2}$.
            \label{enumitem:low-G1-density}
    \end{enumerate}
    Then there exists an embedding of $H$ into $G$ sending elements of $V_i(H)$ to elements of $V_i$.
\end{lemma}

To prove Lemma~\ref{lemma:new-embedding-algorithm}, we follow a very similar strategy to the algorithm of \Graham{}, \Rodl{} and \Rucinski{}.
The additional challenge will be that we must preserve some form of~\ref{enumitem:low-G1-density} throughout the algorithm's execution.
As before, for $i > t$ we define a set $C_i(t)$ consisting of possible vertices for embedding $x_i$ to.
These sets will satisfy
\[
    C_i(t) \subseteq \bigcap_{\substack{x_i x_j \in E(H) \\ j \le t}} N_G(v_j)
,\]
and will be carefully chosen so that the densities $d_{G'}(C_i(t), C_j(t))$ remain small for every $i, j > t$ satisfying $x_i x_j \in E(H)$.
We will update the sets $C_i(t)$ at most $\Delta$ times (when a neighbouring vertex is embedded), and we will ensure that the densities $d_{G'}(C_i(t), C_j(t))$ increase only by a factor of $(1 + O(\frac{1}{\Delta}))$ at every such step.
Together, these imply that the density $d_{G'}(C_i(t), C_j(t))$ will only increase by a constant factor throughout the algorithm.

The details of how we choose $C_i(t)$ are somewhat involved, so instead of discussing the details of this here, we briefly discuss why the method does not extend to graphs $H$ with many triangles.
Suppose $x_i x_j x_k$ is a triangle in $H$, with $i < j < k$.
When embedding vertex $x_i$ at time $t = i$, the candidate sets $C_j(i)$ and $C_k(i)$ will shrink to some subsets
\[
    C_j(i) \subseteq C_j(i - 1) \cap N_G(v_i),\qquad
    C_k(i) \subseteq C_k(i - 1) \cap N_G(v_i)
,\]
and whilst doing so we need to ensure that
\[
    d_{G'}(C_j(i), C_k(i))
\]
does not increase too much relative to $d_{G'}(C_j(i - 1), C_k(i - 1))$.
Our method works very well when only one of these sets is modified at a time, but gives essentially no way to control the increase in density when both sets are updated at once, so we instead use a very trivial bound which results in the $\delta^{2T}$ factor in the statement of Lemma~\ref{lemma:new-embedding-algorithm}

\section{Proof of Theorem~\ref{thm:main}}\label{sec:proof-of-main}

In this section we deduce Theorem~\ref{thm:main} from our embedding lemma, Lemma~\ref{lemma:new-embedding-algorithm}.
We start by applying Lemma~\ref{lemma:new-embedding-algorithm} to show that if a graph can be decomposed into a union of a small number of $H$-free graphs, then it must contain a large subset of low density.

For $r' \ge 0$, $m \ge 2$ and $\delta \in (0, 1)$, we inductively define $F_{\Delta, T}(r', m, \delta)$ by $F_{\Delta, T}(0, 2, \delta) = 2$ and the recurrence relations
\[
    F_{\Delta, T}(r' + 1, 2, \delta)
    = \delta^{-3\Delta} F_{\Delta, T}(r', \Delta + 1, \delta^{2T + 2})
\]
and
\[
    F_{\Delta, T}(r', m, \delta)
    = 2F_{\Delta, T}\left(r', 2, \frac{\delta}{4m} \right) F_{\Delta, T}\left(r', \left\lceil \frac{m}{2} \right\rceil, \delta\right)
\]
for $m > 2$.
A straightforward calculation shows that these satisfy
\[
    F_{\Delta, T}(r, m, \delta)
    = (\delta/m)^{-O(\Delta (10T\log \Delta)^r \log m)}
.\]
Given $r' \leq r$ and an $r$-colouring $E(K_n) = G_1 \cup \cdots \cup G_r$, define $G_{\le r'} = G_1 \cup \cdots \cup G_{r'}$.

\begin{lemma}\label{coro:bound-on-f}
    Let $r' \le r$, $\delta \le \Delta^{-10}$, and $n \ge F_{\Delta, T}(r', m, \delta)|H|$.
    Let $E(K_n) = G_1 \cup \cdots \cup G_r$ be an $r$-colouring with no monochromatic copy of $H$.
    Then there exist pairwise disjoint sets $V_1, \ldots, V_m \subset V(K_n)$ satisfying
    \andequation{
        |V_i| = n / F_{\Delta, T}(r', m, \delta)
    }{
        d_{G_{\le r'}}(V_i, V_j) \le \delta
    }
    for each $i \neq j$.
\end{lemma}

\begin{proof}
    We will use induction on $(r', m)$. We will consider only the case where $m$ is a power of $2$, since the general case is similar. The base case $r' = 0$ is trivial, since $d_{\emptyset}(V_i, V_j) = 0$.

   \emph{Induction step $(r', m) \to (r', 2m)$:} Define
    \[
        F_1
        = F_{\Delta, T}\left(r', 2, \frac{\delta}{8m}\right),
        \qquad
        F_2
        = F_{\Delta, T}(r', m, \delta)
    .\]
    By induction hypothesis and the definition of $F_1$, there exist $X, Y \subset V(K_n)$ satisfying
    \andequation{
        |X| = |Y| = n / F_1
    }{
        d_{G_{\le r'}}(X, Y) \le \frac{\delta}{8m}
    .}
    By Markov's inequality, there exists $X' \subset X$ satisfying $|X'| = \half|X|$ and
    \begin{equation}
        \max_{x \in X'} |N_{G_{\le r'}}(x) \cap Y|
        \le \frac{\delta}{4m} |Y|.
        \label{eq:max-deg-X}
    \end{equation}
    By definition of $F_2$, there exist disjoint sets $V_1, \ldots, V_m \subset X'$ satisfying
    \andequation{
        |V_i| = n / (2F_1 F_2)
    }{
        d_{G_{\le r'}}(V_i, V_j) \le \delta
    }
    for $i \neq j$.
    Since \eqref{eq:max-deg-X} gives
    \[
        d_{G_{\le r'}}\left(\bigcup_{i = 1}^m V_i, Y\right) \le \frac{\delta}{4m}
    ,\]
    there exists $Y' \subset Y$ with $|Y'| = \half |Y|$ and
    \begin{equation}
        \max_{y \in Y'} \left|N_{G_{\le r'}}(y) \cap \bigcup_{i = 1}^m V_i\right|
        \le \frac{\delta}{2m}\left|\bigcup_{i = 1}^m V_i\right|
        .
        \label{eq:max-deg-Y}
    \end{equation}
    Again by definition of $F_2$, there exist disjoint sets $V_{m + 1}, \ldots, V_{2m} \subset Y'$ satisfying
    \andequation{
        |V_i| = n / (2 F_1 F_2)
    }{
        d_{G_{\le r'}}(V_i, V_j) \le \delta
    }
    for $i \neq j$.
    Then $V_1, \ldots, V_{2m} \subset V(K_n)$ are all of size $n / (2 F_1 F_2)$ and satisfy $d_{G_{\le r'}}(V_i, V_j) \le \delta$ for all $i \neq j$ (the cases $i, j \le m$ and $i, j > m$ were noted earlier, and the case $i \le m < j$ follows from \eqref{eq:max-deg-Y}).

    \emph{Induction step $(r', \Delta + 1) \to (r' + 1, 2)$:} We apply
    Lemma~\ref{lemma:new-embedding-algorithm}.
    Let
    \[
        F_1
        = F_{\Delta, T}(r', \Delta + 1, \delta^{2T + 2})
    .\]
    By induction hypothesis, we can find $V_1', \ldots, V_{\Delta + 1}'$ satisfying
    \andequation{
        |V_i'| = n / F_1
    }{
        d_{G_{\le r'}}(V_i', V_j') \le \delta^{2T + 2}
    }
    for each $i \neq j$.
    Since there is no copy of $H$ in $G_{r' + 1}$, applying Lemma~\ref{lemma:new-embedding-algorithm} to $G = G_{r' + 1}$ and $G' = G_{\le r'}$ gives a pair
    $(V_i', V_j')$ that is not bi-$(\delta^{3\Delta}, \delta)$-dense in $G_{\le r' + 1}$.
    Thus there exist sets $X, Y$ satisfying
    \[
        |X|
        = |Y|
        = n / (\delta^{-3\Delta} F_1)
    \]
    and $d_{G_{\le r' + 1}}(X, Y) \le \delta$.
\end{proof}

We now deduce Theorem~\ref{thm:main}.

\begin{proof}[Proof of Theorem~\ref{thm:main}]
    Let $n = F_{\Delta, T}(r, 2, \Delta^{-10})|H|$ and let $E(K_n) = E(G_1) \cup \cdots \cup E(G_r)$ be an $r$-colouring.
    If each $G_i$ is $H$-free, then by Lemma~\ref{coro:bound-on-f} there exist disjoint $V_1, V_2 \subset V(K_n)$ satisfying $d_{G_{\le r}}(V_i, V_j) < 1$, which is impossible.
    Therefore, in any $r$-colouring of $K_n$, some $G_i$ contains a copy of $H$.
    So $R_r(H) \le n \le 2^{\Delta^{1 + o(1)}}|H|$.
\end{proof}

\section{A multicolour embedding algorithm}\label{sec:embedding-algorithm}

In this section, we deduce Lemma~\ref{lemma:new-embedding-algorithm} from Lemma~\ref{lemma:main-lemma}. Lemma~\ref{lemma:main-lemma} is our procedure for embedding a single vertex, and we prove it in the next section.

Let the vertices of $H$ be $x_1, \ldots, x_h$.
At step $t$ of the algorithm, we choose some $v_t \in V(G)$ to be the image of
$x_t$ in the embedding that we are trying to construct.
We also construct sets $C_i(t)$ which represent the set of
candidate vertices for $x_i$ at time $t$.
These sets will be defined for every $i > t$, or in other words, for every vertex that hasn't yet been embedded.
When choosing vertex $v_t$, we will choose from $C_t(t - 1)$.

To initialise these sets, we set $C_i(0) = V_j$ for each $1 \le i \le h$, where $j$ is such that $x_i \in V_j(H)$.
For $t > 0$,  if $x_i x_t \not\in E(H)$ then we set $C_i(t) = C_i(t - 1)$, and
otherwise $C_i(t)$ will be a carefully chosen subset of $C_i(t - 1) \cap
N_G(v_t)$.
This definition of $C_i(t)$ ensures that $C_i(t) \subset N_G(v_j)$ for every
$j \le t$ satisfying $x_j x_i \in E(H)$, and hence the final choice of vertices
will be an embedding of $H$.

While running the algorithm, we will need to ensure that the sets $C_i(t)$ don't decrease in size too fast, and that the density between sets given by the assumption \ref{enumitem:low-G1-density} does not increase too fast.
Specifically, we will maintain the following:
\begin{enumerate}[label=(\roman*)]
    \item If $i > t$, that is, $x_i$ is a vertex that hasn't yet
        been embedded, then
        \[
            |C_i(t)|
            \ge \delta^{2x(i, t)} |C_i(0)|
        ,\]
        where $x(i, t) = |N_H(x_i) \cap \{x_1, \ldots, x_t\}|$ is the number of
        neighbours of $x_i$ that have been embedded so far.
        \label{enumitem:cit-size}
    \item If $i, j > t$ and $x_i x_j \in E(H)$, that is, $x_i x_j$
        is an edge of $H$ such that neither endpoint vertex has been embedded
        yet, then
        \[
            d_{G'}(C_i(t), C_j(t))
            \le \left( 1 + \frac{10}{\Delta} \right)^{x(i, t) + x(j, t)}
            \delta^{2T - 2T(i, j, t) + 2}
        ,\]
        where $T(i, j, t) = |N_H(x_i) \cap N_H(x_j) \cap \{x_1,
        \ldots, x_t\}|$ is the number of vertices in $H$ that have been embedded
        so far that form a triangle with $x_i x_j$.
        \label{enumitem:density-upper-bound}
\end{enumerate}

The following lemma, which we prove in the next section, will handle the process of choosing a suitable vertex $v_t \in C_t(t - 1)$.
We will apply the lemma with functions
\[
    f_k(y)
    = |N_{G'}(y) \cap C_{j_k}(t - 1)|
,\]
where $\{j_1, \ldots, j_{\Delta'}\} = \{j > t : x_j x_i \in E(H)\}$, and the output of the lemma will then give suitable subsets $C_i(t) \subseteq C_i(t - 1)$.

\begin{lemma}\label{lemma:main-lemma}
    Let $G$ be a bipartite graph with parts $X \cup Y$ such that $(X, Y)$ is bi-$(\frac{1}{8\Delta^2}, \Delta^{-6\Delta}, \rho)$-dense in $G$, and let $f_1, \ldots, f_\Delta : Y \to \R_{\ge 0}$.
    Then for at least a $(1 - \frac{1}{2\Delta})$-proportion of vertices $v \in X$, there exists a subset $Y_v \subset N(v)$ satisfying
    \begin{equation}
        |Y_v| \ge \left( 1 - \frac{3}{\Delta} \right) \rho|Y|
        \qquad\text{and}\qquad
        \E_{Y_v} f_i
        \le \left( 1 + \frac{5}{\Delta} \right) \E_Y f_i
        \label{eq:main-lemma-density-cond}
    \end{equation}
    for all $i$.
\end{lemma}

We finish this section by deducing Lemma~\ref{lemma:new-embedding-algorithm} from Lemma~\ref{lemma:main-lemma}.

Note that at time $t = 0$, both \ref{enumitem:cit-size} and \ref{enumitem:density-upper-bound} hold.
To maintain \ref{enumitem:cit-size} and \ref{enumitem:density-upper-bound} for each $t > 0$, we use the following observation.

\begin{observation}\label{observation:i-ii-sufficient}
    Suppose that \ref{enumitem:cit-size} and \ref{enumitem:density-upper-bound}
    hold at time $t - 1$.
    Let $v_t \in C_t(t - 1)$ and suppose that for each $i > t$ satisfying $x_i
    x_t \in E(H)$, there is a set $C_i(t) \subseteq C_i(t - 1) \cap
    N_G(v_t)$ satisfying $|C_i(t)| \ge \delta^2 |C_i(t - 1)|$ and
    \begin{equation}
        d_{G'}(C_i(t), C_j(t - 1))
        \le \left( 1 + \frac{10}{\Delta} \right) d_{G'}(C_i(t - 1), C_j(t - 1))
        \label{eq:density-cit-cjt1}
    \end{equation}
    for all $j > t$ with $x_i x_j \in E(H)$.
    Then for any such choice of sets $C_i(t)$, \ref{enumitem:cit-size} and
    \ref{enumitem:density-upper-bound} are satisfied at time $t$.
\end{observation}

\begin{proof}
    The fact that \ref{enumitem:cit-size} holds is trivial.
    To see why \ref{enumitem:density-upper-bound} holds, note that if $x_j x_t
    \notin E(H)$, then $C_j(t - 1) = C_j(t)$, so \eqref{eq:density-cit-cjt1}
    already gives the required upper bound on $d_{G'}(C_i(t), C_j(t))$.
    If $x_j x_t \in E(H)$, then the required bound instead follows by
    combining \eqref{eq:density-cit-cjt1} with the trivial bound
    \[
        d_{G'}(C_i(t), C_j(t))
        \le \frac{|C_j(t - 1)|}{|C_j(t)|} d_{G'}(C_i(t), C_j(t - 1))
    ,\]
    and using $|C_j(t)| \ge \delta^2|C_j(t - 1)|$.
\end{proof}

Fix some $i > t$ such that $x_i x_t \in E(H)$.
Define $\rho = \half \delta$, $X = C_t(t - 1)$, 
\[
    Y
    = \left\{y \in C_i(t - 1) : \frac{|N_{G'}(y) \cap C_t(t - 1)|}{|C_t(t
    - 1)|} \le \Delta d_{G'}(C_i(t - 1), C_t(t - 1))\right\}
,\]
and $f_k(y) = |N_{G'}(y) \cap C_{j_k}(t - 1)|$, where $\{j_1, \ldots, j_{\Delta'}\} = \{j > t : x_j x_i \in E(H)\}$.
Note that by Markov's inequality $|Y| \ge \left(1 - \frac{1}{\Delta}\right)|C_i(t - 1)|$ and hence
\[
    \frac{\E_Y f_k}{|C_{j_k}(t - 1)|}
    = d_{G'}(Y, C_{j_k}(t - 1))
    \le \left(1 - \frac{1}{\Delta}\right)^{-1} d_{G'}(C_i(t - 1), C_{j_k}(t - 1))
.\]
Combining this with the upper bound on $\E_{Y_v} f_k$ given by Lemma~\ref{lemma:main-lemma} gives
\[
    d_{G'}(Y_v, C_{j_k}(t - 1))
    = \frac{\E_{Y_v} f_k}{|C_{j_k}(t - 1)|}
    \le \left( 1 + \frac{5}{\Delta} \right) \frac{\E_Y f_k}{|C_{j_k}(t - 1)|}
    \le \left( 1 + \frac{10}{\Delta} \right) d_{G'}(C_i(t - 1), C_{j_k}(t - 1))
,\]
so setting $C_i(t) = Y_v$ satisfies the assumptions of Observation~\ref{observation:i-ii-sufficient}.

We now apply Lemma~\ref{lemma:main-lemma} to the bipartite graph $G[X, Y]$.
We first need to verify that the bi-density assumption required by Lemma~\ref{lemma:main-lemma} holds.

\begin{observation}
    For $X$ and $Y$ defined as above, $(X, Y)$ is bi-$(\frac{1}{8\Delta^2}, \Delta^{-6\Delta}, \half\delta)$-dense in $G$.
\end{observation}

\begin{proof}
    Suppose $X' \subset X$, $Y' \subset Y$ with $|X'| \ge \frac{1}{8\Delta^2}
    |X|$ and $|Y'| \ge \Delta^{-6\Delta} |Y|$.
    Note that
    \begin{equation}
        d_{G'}(X', Y')
        \le 8\Delta^2 d_{G'}(X, Y')
        \le 8\Delta^3 d_{G'}(C_i(t - 1), C_t(t - 1))
        \le \half \delta
        ,
        \label{eq:xpyp-density}
    \end{equation}
    where the second inequality makes use of the definition of $Y$, and the last inequality uses \ref{enumitem:density-upper-bound} and $\delta \le \Delta^{-10}$.
    Also, by \ref{enumitem:cit-size} we have
    \[
        |X'|
        \ge \frac{1}{8\Delta^2} |C_t(t - 1)|
        \ge \delta^{3\Delta} |C_t(0)|
    \]
    and
    \[
        |Y'|
        \ge \left( 1 - \frac{1}{\Delta} \right) \Delta^{-6\Delta} |C_i(t - 1)|
        \ge \delta^{3\Delta} |C_i(0)|
    .\]
    Recall that assumption \ref{enumitem:union-bidense} states that $(C_t(0), C_i(0))$ is bi-$(\delta^{3\Delta}, \delta)$-dense in $G \cup G'$, so the lower bounds on $|X'|$ and $|Y'|$ imply $d_{G \cup G'}(X', Y') \ge \delta$.
    With \eqref{eq:xpyp-density}, this gives $d_G(X', Y') \ge \half \delta$.
\end{proof}

For each fixed $i > t$ such that $x_i x_t \in E(H)$, we now deduce by Lemma~\ref{lemma:main-lemma} that for at least a $(1 - \frac{1}{2\Delta})$-proportion of vertices $v \in C_t(t - 1)$ there exists a set $C_i(t) \subseteq C_i(t - 1) \cap N_G(v)$ satisfying the assumptions of Observation~\ref{observation:i-ii-sufficient}.
Since there are at most $\Delta$-many such indices $i$, the union bound implies that for at least half of the vertices $v \in C_t(t - 1)$ there exists a collection of sets $C_i(t)$ satisfying the assumptions of Observation~\ref{observation:i-ii-sufficient}.
In particular, since \ref{enumitem:cit-size} implies $\half|C_t(t - 1)| \ge |V_j(H)|$, we can pick some $v_t \in C_t(t - 1)$ distinct from $v_1, \ldots, v_{t - 1}$ and satisfying the assumptions of Observation~\ref{observation:i-ii-sufficient}.
This completes the proof of Lemma~\ref{lemma:new-embedding-algorithm}.

\section{Proof of Lemma~\ref{lemma:main-lemma}}\label{sec:proof-of-main-lemma}

Note that for fixed $i$, the number of vertices satisfying $f_i(y) \ge \Delta^2 \E_Y f_i$ is at most $|Y| / \Delta^2$ by Markov's inequality, and therefore the set
\[
    Y_{\text{low}}
    = \big\{y \in Y : \forall i, f_i(y) < \Delta^2 \E_Y f_i\big\}
\]
satisfies $|Y_{\text{low}}| \ge (1 - \frac{1}{\Delta})|Y|$.

For $\tau \in \{0, \ldots, \Delta^3 - 1\}^\Delta$, define the set of vertices of type $\tau$ as
\[
    T_\tau
    = \left\{y \in Y_{\text{low}} : \forall i, \frac{f_i(y)}{\E_Y f_i} \in \left[\frac{\tau_i}{\Delta}, \frac{\tau_i + 1}{\Delta}\right)\right\}
.\]
These sets are defined such that each $f_i$ is approximately constant on each $T_\tau$, and in particular we have
\begin{equation}
    \big|\E_{T'} f_i - \E_{T''} f_i\big|
    \le \frac{\E_Y f_i}{\Delta}
    \label{eq:ytau-subset-densities}
\end{equation}
for every $i$ and $T', T'' \subset T_\tau$.
Note that the sets $T_\tau$ partition $Y_{\text{low}}$: they contain all of $Y_{\text{low}}$ because we removed exceptional vertices when defining $Y_{\text{low}}$ in the first step, and they are disjoint by definition.

Arbitrarily partition each $T_\tau$ into
\[
    T_\tau
    = C_{\tau, 1} \cup \cdots \cup C_{\tau, m_\tau} \cup R_\tau
,\]
with each $C_{\tau, j}$ satisfying $|C_{\tau, j}| = \Delta^{-5\Delta}|Y_{\text{low}}|$
and remainder $R_\tau$ satisfying $|R_\tau| < \Delta^{-5\Delta}|Y_{\text{low}}|$.
Let $\mathcal{C}$ be the set of all $C_{\tau, j}$ and define
\[
    U
    = \bigcup_{\tau, j} C_{\tau, j}
    = Y_{\text{low}} \setminus \bigcup_\tau R_\tau
.\]
Note that
$(\Delta^3)^{\Delta} \cdot \Delta^{-5\Delta} < \frac{1}{\Delta}$ implies
$|U| \ge \left( 1 - \frac{1}{\Delta} \right) |Y_{\text{low}}|$ and thus $|U| \ge
\left( 1 - \frac{2}{\Delta} \right) |Y|$.

Our strategy for constructing $Y_v$ will make use of the following observation.

\begin{observation}\label{observation:density-of-representative-subsets}
    Let $\mathcal{C}' \subset \mathcal{C}$ with $|\mathcal{C} \setminus
    \mathcal{C}'| \le \frac{1}{4\Delta} |\mathcal{C}|$.
    For each $C \in \mathcal{C}'$, let $C' \subset C$ be a set satisfying $|C'| = \rho |C|$.
    Then the set
    \[
        S'
        = \bigcup_{C \in \mathcal{C}'} C'
    \]
    satisfies $|S'| \ge \left(1 - \frac{3}{\Delta}\right) \rho |Y|$ and
    \begin{equation}
        \E_{S'} f_i
        \le \left( 1 + \frac{5}{\Delta} \right) \E_Y f_i
        \label{eq:obs-density-conclusion}
    \end{equation}
    for all $i$.
\end{observation}

\begin{proof}
    Let $S = \bigcup_{C \in \mathcal{C}'} C$.
    Then $|S'| = \rho |S|$ and
    \begin{equation}
        \frac{|S|}{|Y|}
        \ge \left( 1 - \frac{2}{\Delta} \right)
        \frac{|S|}{|U|}
        = \left( 1 - \frac{2}{\Delta} \right)
        \frac{|\mathcal{C}'|}{|\mathcal{C}|}
        \ge \left( 1 - \frac{3}{\Delta} \right)
        .
        \label{eq:size-yvoverline}
    \end{equation}
    Thus $|S'| \ge \left( 1 - \frac{3}{\Delta} \right) \rho |Y|$.

    To prove \eqref{eq:obs-density-conclusion}, note that
    \[
        \E_S f_i
        = \frac{1}{|\mathcal{C}'|} \sum_{C \in \mathcal{C}'} \E_C f_i
        =\E_{C \in \mathcal{C}'} \E_C f_i
    \]
    and
    \[
        \E_{S'} f_i
        = \frac{1}{|\mathcal{C}'|} \sum_{C \in \mathcal{C}'} \E_{C'} f_i
    .\]
    By \eqref{eq:ytau-subset-densities}, we have $\E_{C'} f_i \le \E_C f_i +
    \E_Y f_i / \Delta$, and hence
    \[
        \E_{S'} f_i
        \le \E_S f_i + \frac{\E_Y f_i}{\Delta}
    .\]
    Note that \eqref{eq:size-yvoverline} implies $\E_S f_i \le
    \left( 1 - \frac{3}{\Delta} \right)^{-1} \E_Y f_i$, and combining this
    with the above inequality gives the desired bound on $\E_{S'} f_i$.
\end{proof}

For each $C \in \mathcal{C}$ we define the set of vertices that are bad for $C$
as
\[
    X_C
    = \{v \in X : |N(v) \cap C| < \rho|C|\}
.\]
These satisfy $|X_C| < \frac{1}{8\Delta^2}|X|$, as otherwise $(X_C, C)$ would
be a witness that $(X, Y)$ is not bi-$(\frac{1}{8\Delta^2}, \Delta^{-6\Delta},
\rho)$-dense.
For each $v \in X$, define the set of $C \in \mathcal{C}$ that are bad for $v$
as
\[
    \mathcal{C}_v
    = \{C \in \mathcal{C} : |N(v) \cap C| < \rho|C|\}
.\]
Since $|X_C| < \frac{1}{8\Delta^2}|X|$ for each $C$, at most a
$\frac{1}{2\Delta}$-proportion of $v \in X$ satisfy $|\mathcal{C}_v| >
\frac{1}{4\Delta}|\mathcal{C}|$.
So it suffices to show that if $|\mathcal{C}_v| \le \frac{1}{4\Delta} |\mathcal{C}|$, then
there exists a set $Y_v$ of the desired form.

Suppose $v \in X$ satisfies $|\mathcal{C}_v| \le \frac{1}{4\Delta}|\mathcal{C}|$.
Let $\mathcal{C}' = \mathcal{C} \setminus \mathcal{C}_v$, and for each $C \in
\mathcal{C}'$ let $C'$ be any subset of $N(v) \cap C$ of size $\rho |C|$ (such a
set exists by the definition of $\mathcal{C}_v$).
Then applying Observation~\ref{observation:density-of-representative-subsets} and setting $Y_v = S'$ gives a set of the desired form.

\section{Acknowledgements}
We would like to thank our supervisor Julian Sahasrabudhe for many useful discussions and comments on the paper. 

\bibliographystyle{plain}
\bibliography{ref.bib}

\end{document}